\documentclass[a4paper,USenglish,nolineno]{socg-lipics-v2021}

\usepackage{bm}
\usepackage{graphicx} 

\DeclareMathOperator{\vol}{vol}
\DeclareMathOperator{\svol}{vol_\pm}

\title{Proof of a Conjecture for Median-dual Regions in an Arbitrary Number of Dimensions}

\author{Guillaume Moroz}{Universit\'e de Lorraine, CNRS, Inria, LORIA, F-54000 Nancy, France}{guillaume.moroz@inria.fr}{https://orcid.org/0009-0003-8484-1287}{}

\author{David M. Williams}{Department of Mechanical Engineering and Department of Mathematics, Pennsylvania State University, University Park, Pennsylvania, 16801, United States of America}{david.m.williams@psu.edu}{https://orcid.org/0009-0009-9137-1416}{}

\authorrunning{G. Moroz and D. Williams}

\ccsdesc{Mathematics of computing $\rightarrow$ Partial differential equations, Theory of computation $\rightarrow$ Computational geometry}

\keywords{Dual regions, Dual tessellations, Polytopal cell complexes, Piecewise-linear complexes, Directed-hyperarea vectors}

\begin{document}

\maketitle

\begin{abstract}
    Median-dual regions are an important component of modern finite volume methods for solving partial differential equations. In principle, these regions enable efficient and accurate methods which can be generalized to an arbitrary number of dimensions. However, until recently, very little was known about the geometric properties of median-dual regions in dimensions $d \geq 4$. To the authors' knowledge, Tufillaro et al.~``Edge-Based Discretizations on Triangulations in Any Dimension, With Special Attention to Four-Dimensional Space,'' International Journal for Numerical Methods in Fluids, (2026), were the first researchers to study the properties of these regions in dimension~4. In their work, they derived explicit identities for the volumes of the dual regions and for the \emph{directed-hyperarea} vectors, the latter of which are necessary for computing numerical fluxes through the facets of the dual regions. These identities only depend on the original triangulation (from which the dual tessellation is extracted), and crucially do not require explicit construction of the median-dual regions themselves. However, despite these advances, the work of Tufillaro et al.~did not prove the directed-hyperarea vector identity in the general case, for $d \geq 5$. The identity in this case was merely stated as a conjecture. In this paper, we prove the conjecture for the first time, opening up a new frontier for finite volume methods in higher dimensions.
\end{abstract}

\section{Introduction}

\subparagraph{Motivation and applications} Despite recent advances in artificial intelligence (AI) and machine learning (ML), there is still significant interest in numerically solving \emph{spatiotemporal} partial differential equations (PDEs) for problems in fluid dynamics, structural mechanics, and electromagnetics, as well as \emph{phase-spatiotemporal} PDEs for problems in plasma physics, rarefied gas dynamics, and radiation transport. Here, by \emph{spatiotemporal}, we mean pertaining to space and time, and by \emph{phase-spatiotemporal}, we mean pertaining to momentum, space, and time. We stress that the numerical solutions of these dynamic PDEs provide accurate predictions of important physics, as well as \emph{ground truth} data for training more lightweight AI and ML models. 

Unfortunately, many of the existing methods for solving dynamic PDEs do not scale effectively with the spatiotemporal or phase-spatiotemporal  dimensions of modern problems, nor do they fully leverage the capabilities of massively-parallel computing architectures. For example, the most popular approach for solving spatiotemporal PDEs is the \emph{method of lines} (MOL)~\cite{HundsdorferVerwer2003,LeVeque2007}. In this approach, the spatial portion of the PDE is discretized using a finite volume, finite element, or finite difference method, and the temporal portion is discretized using a multi-step or Runge-Kutta method. MOL often yields a highly-efficient spatial discretization and a degree of spatial parallelism; however, the temporal discretization is often limited to serial time marching. Furthermore, multi-processor scaling is difficult to maintain, as the spatial parallelism becomes less and less effective on greater numbers of processors due to communication overhead costs. 

A similar set of issues arise when MOL is applied to phase-spatiotemporal PDEs. However, new challenges also appear, as it is now necessary to discretize the phase space. For example, in the field of rarefied gas dynamics, the momentum  directions of the phase space are often discretized using a lattice method (e.g.~the \emph{Lattice Boltzmann method}~\cite{GuoShu2013,Kruger2017,Mohamad2019,Succi2018}). Here, the individual particles are only allowed to move along certain directions of the predetermined lattice. This approach can be effectively parallelized; however, it introduces physical errors into the solution via a phenomenon called the \emph{ray effect}~\cite{Lathrop1968,ZhuZhongXu2020}. In particular, the directions of the lattice appear as artificial lines (rays) in the final solution~\cite{ganeshan2021implicit,HammerFritzBedoyaMartinez2021}. One may avoid this issue by increasing the number of lattice directions, but this becomes expensive, and only masks the underlying problem. 

A clear remedy for the issues discussed above is to discretize sections (or the entirety) of the spatiotemporal or phase-spatiotemporal domains using a \emph{single discretization method}. This enables space-time parallelism, and completely removes the need for sequential time marching. Furthermore, it enables us to scale the problem size upwards by adjusting the time interval size upwards, thereby ensuring that each processor continues to have enough work relative to its communication burdens. Finally, it effectively eliminates the ray effect for phase-spatiotemporal problems. 

In what follows, we will refer to the single-discretization methods (above) as \emph{space-time methods} and \emph{phase-space-time methods}.

\subparagraph{Dimensionality concerns} The key challenge with space-time methods and phase-space-time methods is that they operate in moderate-dimensional spaces, $d = $ 4--7. For example, if we seek to solve the incompressible Navier-Stokes equations using a space-time method, this requires constructing solutions on a domain in $\mathbb{R}^4$, as there are three spatial dimensions and one temporal dimension~\cite{panton2024incompressible}. Similarly, if we seek to solve the Boltzmann equation using a phase-space-time method, this requires solutions on a domain in $\mathbb{R}^7$, as there are three phase-space dimensions, three spatial dimensions, and one temporal dimension~\cite{Cercignani1988,CercignaniIllnerPulvirenti1994}. With the above discussion in mind, it becomes critical for us to:
\begin{itemize}
    \item Form a tessellation for the spatiotemporal domain or the phase-spatiotemporal domain. Here, by \emph{tessellation}, we mean a conforming subdivision of the domain $\Omega \subset \mathbb{R}^d$ into $d$-dimensional polytopes which form a piecewise-linear complex.
    \item Construct a discretization, which produces accurate solutions on the tessellation of $\Omega$. Recall that a \emph{discretization} or \emph{discretization method} is a finite volume, finite element, or finite difference method. 
\end{itemize}
Broadly speaking, both tasks (above) are ongoing areas of research. However, in this paper, we direct our attention towards the second task. In what follows, we will briefly discuss the requirements of discretization strategies, and then settle on a particular finite volume method which we find most promising. 


\subparagraph{Discretization methods} We seek a discretization method in dimensions $d = $ 4--7, which has the following characteristics:

\begin{enumerate}
    \item \emph{Accuracy}. The numerical solution of the discretization method must converge towards the exact solution of the PDE at a rate of at least second order.
    \item \emph{Efficiency}. The computational cost in FLOPs of the discretization method must scale with a polynomial of the dimension, $P(d)$. 
    \item \emph{Flexibility and robustness}. The discretization method must be capable of operating on unstructured, polytopal tessellations of the domain $\Omega$. The discretization should produce accurate results on tessellations with low-quality cells. These cells may have very small/large dihedral angles, as well as very small volumes.
\end{enumerate}

In this work, we focus on a particular class of finite volume methods\footnote{Technically speaking, these methods are hybrid methods, which combine aspects of traditional finite volume and finite element methods. Nevertheless, they are usually viewed as finite volume methods.}
which satisfy the requirements (above). These methods are often called \emph{edge-based}, \emph{node-centered} methods. They serve as the foundation for many modern PDE solvers, including NASA's FUN3D~\cite{fun3d_manual:NASA20240006306,barth_AIAA1991,DebiezDervieux:CF2000,GaoHabashiFossatiIsolaBaruzzi_AIAA2017-0085,Haselbacher_Blazek_AIAAJ2000,dlr-tau-digital-x,mavriplis_long:AIAA2010,nakashima_watanabe_nishikawa:Japan2014,sierra-primo:AIAA2002}. These methods operate on a triangulation in $\mathbb{R}^d$, where usually $d \leq 3$. They are called \emph{node-centered} methods, as the state vector of the PDE is stored at the nodes of the triangulation. In order to update the solutions at the nodes, dual regions are implicitly or explicitly created around each node. One computes the fluxes of mass, momentum, or energy through the facets of the dual regions, and then uses these fluxes (and Stokes' theorem) to update the solutions at the nodes. The update process is performed along the edges which emanate from each node, as these are the duals of the region's facets. Because of this edge-based update, the methods are called \emph{edge-based}.

The edge-based, node-centered methods are 2nd- or 3rd-order accurate, depending on the precise formulation~\cite{Katz_Sankaran_JCP:2011,katz_sankaran:JSC_DOI,diskin_thomas:AIAA2012-0609,liu_nishikawa_aiaa2016-3969}. In addition, they are extremely efficient, as their computational cost in FLOPs scales with $P(d)$, (see the analysis in~\cite{TWNijnmf26}). Finally, they can produce accurate results on triangulations with very poor quality simplices, including simplices with zero or negative volumes~\cite{nishikawa_aiaa2017-4295}. The methods will produce accurate results, as long as the volumes of the dual regions themselves are positive---which is still possible even if some of the associated simplices have negative or zero volumes.

\subparagraph{Median-dual regions}

It is common to develop edge-based, node-centered methods based on \emph{median-dual} regions of a triangulation. In particular, if we build a triangulation of a point sample $\mathcal{P} \subset \mathbb{R}^d$, then for each $p \in \mathcal{P}$ we can form the following dual region:

\begin{definition}[Median-dual region]
\label{def:median}
    The median-dual region MDR$(p)$ for the point $p \in \mathcal{P}$ is the region formed as follows: 
    \begin{itemize}
        \item Take each ambient simplex $F^d$ which shares the node $p$. 
        \item Identify all face sequences $F_0 \subset F_1 \subset \cdots \subset F_m \subset \cdots \subset F^d$, where $F_m$ is an $m$-dimensional face and $F_0 = p$. Here, each face in the sequence contains the node~$p$.
        \item Compute the centroid of each face in each sequence.
        \item Take the convex hull of the centroids of the faces in each sequence.
        \item Take the union across all convex hulls.
    \end{itemize}
\end{definition}

\begin{remark}
       We note that the median-dual regions are usually \emph{not} convex, as the union of convex regions is not guaranteed to be  convex itself.
\end{remark}

Evidently, median-dual regions are not the only possible choice for the edge-based, node-centered methods: one may consider alternative dual regions, such as Voronoi duals, centroidal duals, incenter duals, etc. However, as  argued in~\cite{TWNijnmf26}, these regions have disadvantages relative to median-dual regions. For example, Voronoi dual regions can only be formed on Delaunay triangulations. In addition, incenter dual-regions require the computations of the incenters based on linear systems of equations which become large as $d$ increases. 

Perhaps the strongest reason for choosing median-dual regions is that one does \emph{not} have to explicitly form the regions. It is sufficient to compute the volumes of the dual regions, and their \emph{directed-hyperarea vectors}. The volume of each region is used to properly scale  forcing terms which appear in the PDEs under consideration; whereas the directed-hyperarea vectors are used to compute the fluxes through the dual-region facets. In~\cite{nishikawa2025efficient}, Nishikawa first showed that computing the volumes and directed-hyperarea vectors of median-dual regions was possible, even without explicitly forming the regions. He constructed formulas for the volumes and directed-hyperarea vectors in dimensions $d = 2$ and $d = 3$. These formulas only depended on the ambient dimension, normal vectors, and volumes of simplices in the triangulation. This work was successfully extended to dimension $d = 4$ by Nishikawa and coworkers (see Tufillaro et al.~\cite{TWNijnmf26}). Here, the formulas for the median-dual region volumes and directed-hyperarea vectors were written for arbitrary dimension $d$. The formula for the volumes was proven (see Theorem 1 of~\cite{TWNijnmf26}). However, the formula for the directed-hyperarea vectors was given as a conjecture (see Conjecture 1 of~\cite{TWNijnmf26}), and only proven for the case of~$d = 4$.

\subparagraph{Contributions of the current work}

In this work, we restate the conjecture from~\cite{TWNijnmf26}, and construct a proof for the case without boundary (Section~\ref{sec:interior} and Theorem~\ref{thm:equality}) and with boundaries (Section~\ref{sec:boundary} and Theorem~\ref{thm:general}). We believe that this is a critical step towards developing efficient, edge-based, node-centered methods in $\mathbb{R}^d$ for $d\geq 5$.

\subparagraph{The setting} In Sections~\ref{sec:interior} and~\ref{sec:boundary}, we will assume that $d \geq 2$, and that the median-dual regions are formed on a conforming triangulation of a bounded $d$-dimensional domain $\Omega \subset \mathbb{R}^d$. Here, a triangulation is considered a collection of non-degenerate $d$-simplices (of strictly positive volume), such that every $(d-1)$-face is incident to exactly two $d$-simplices if it lies in the interior of $\Omega$, and to exactly one $d$-simplex if it lies on $\partial \Omega$. We note that the proposed method can also work (in numerical experiments) for the case of zero- or negative-volume simplices. However, for the sake of simplifying the subsequent proofs, we do not consider this case in what follows. 

\section{Main result}
\label{sec:interior}
\begin{figure}
    \centering
    \includegraphics[width=0.45\linewidth]{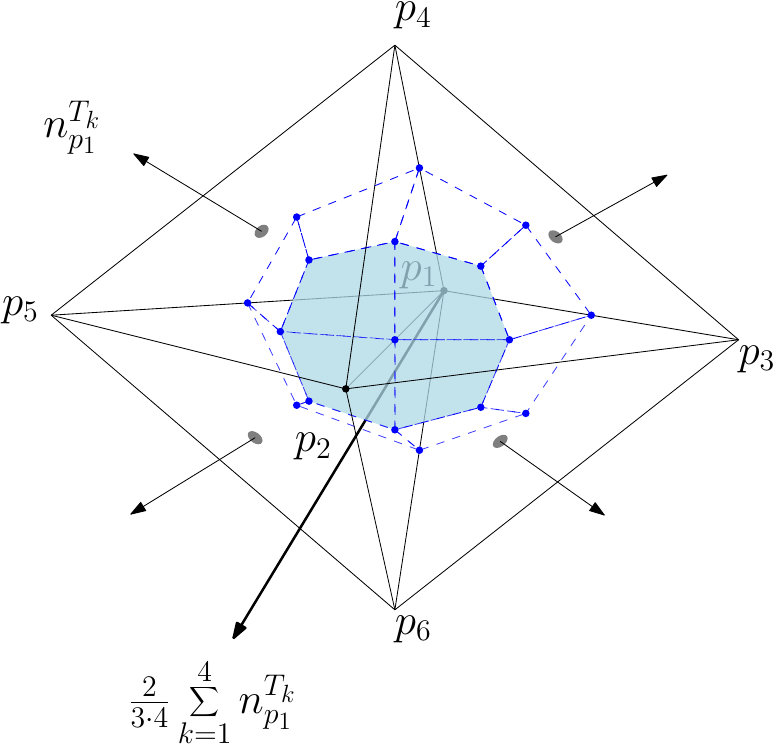}
    \quad
    \includegraphics[width=0.45\linewidth]{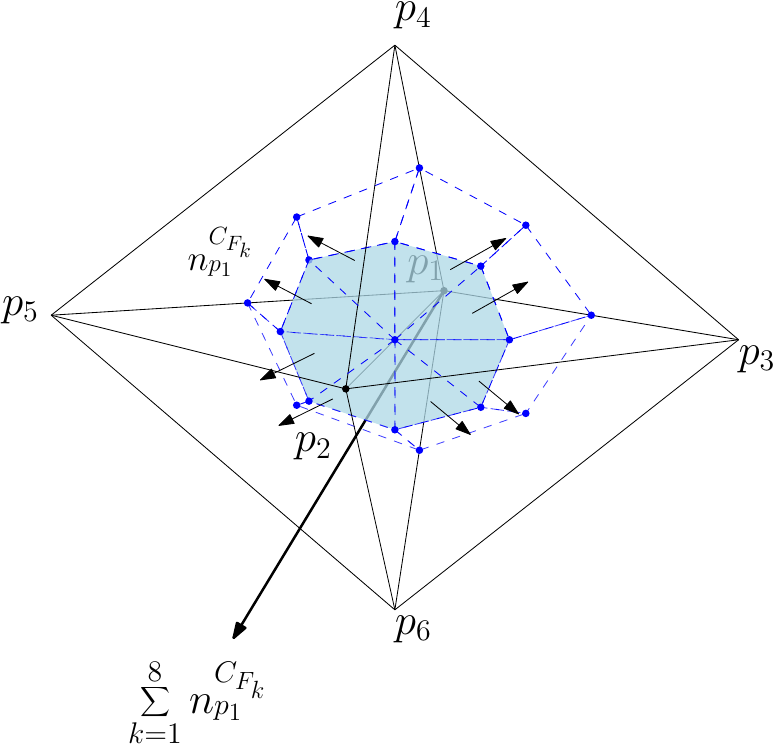}
    \caption{Geometric comparison around an interior edge: the directed-hyperarea vectors of the opposite $(d-1)$-faces in the incident input simplices (left) and the corresponding median-dual facets around the edge midpoint (right) have proportional sums (Theorem~\ref{thm:equality}).}
    \label{fig:equality}
\end{figure}

 Our main result is an identity relating directed-hyperarea vectors associated to the input triangulation and the median-dual regions, as illustrated in Figure~\ref{fig:equality}. A directed-hyperarea vector can be seen as a generalization of the cross product in higher dimensions.

\begin{definition}[Directed-hyperarea vector]
    Let $T$ be a $d$-dimensional simplex of non-zero volume, given by the points $\bm p_1,\ldots,\bm p_{d+1} \in \mathcal{P} \subset \mathbb R^d$, and denote by $H_{\bm p_1}$ the $(d-1)$-dimensional facet of $T$ opposite to $\bm p_1$. The \emph{directed-hyperarea vector} denoted by $\bm n^T_{\bm p_1}$ is the vector orthogonal to $H_{\bm p_1}$, such that its magnitude equals the hypervolume of $H_{\bm p_1}$, and its direction is opposite to $\bm p_1$. 
\end{definition} 

\begin{remark}
    \label{rem:vector}
    Let $A$ be the matrix: 
    \[ A := \bordermatrix{
&\bm p_1 & \bm p_2 & \cdots & \bm p_{d+1}\cr
x_1 & \vdots & \vdots & & \vdots \cr
\,\vdots& \vdots & \vdots & & \vdots \cr
x_{d}&\vdots &\vdots &  & \vdots \cr
&1 & 1 & \cdots & 1 \cr}. \]
    Let $\eta(A)=0$ if $\det(A) > 0$ and $\eta(A)=1$ otherwise. Then the $k$-th component of $\bm n^T_{\bm p_1}$ is:
\[(-1)^{k+\eta(A)} \frac{\det(M_{k,1})}{(d-1)!},\]
where $M_{i,j}$ is the sub-matrix of $A$ with the $i$-th row and the $j$-th column removed.\hfill$\blacktriangleleft$
\end{remark}

Given $d$ points $\bm q_1, \ldots, \bm q_{d}$ in $\mathbb R^{d-1}$, let $Q$ be the matrix formed by the columns $(\bm q_1, 1), \ldots, (\bm q_{d}, 1)$. Then we define the \emph{signed volume} :
\[\svol(\bm q_1,\ldots, \bm q_{d}) := \frac{\det(Q)}{(d-1)!}.\]
In particular, the $k$-th component of $\bm n^T_{\bm p_1}$ is $(-1)^{k+\eta(A)}$ times the signed volume of the simplex formed by the projection of $\bm p_2,\ldots,\bm p_{d+1}$ on to the coordinates $x_1,\ldots,x_{k-1},x_{k+1},\ldots,x_d$.

Before stating our main result, we also introduce the concept of complete flags, of $m$-face associated to the input triangulation, and their relation to the $d$-dimensional simplexes that triangulate a median-dual region of a point $p \in \mathcal P$ defined in Definition~\ref{def:median}.

\begin{definition}
    An \emph{$m$-face} is a set of nodes $T := \{\bm p_1,\ldots,\bm p_{m+1}\} \subset \mathcal P$ such that the convex hull of $T$ is an $m$-dimensional face of the input triangulation.

    \sloppypar A \emph{complete flag} is a sequence of nodes $F := (\bm p_1,\ldots,\bm p_{d+1})\in \mathcal P^{d+1}$ such that $\{\bm p_1,\ldots,\bm p_{m+1}\}$ is an $m$-face for all $0 \leq m \leq d$.
    
    Finally, given a complete flag $F$, we denote by $C_{F}$ the convex hull of the centroids $\bm p_1, \frac{\bm p_1+\bm p_2}2,\ldots, \frac{\bm p_1+\cdots+\bm p_{d+1}}{d+1}$. In particular, $C_{F}$ is a $d$-dimensional simplex of the median-dual region of $\bm p_1$, and $\bm n_{\bm p_1}^{C_F}$ is the directed-hyperarea vector associated to the facet of the median-dual region of $\bm p_1$, opposite to $\bm p_1$ in $C_F$.
\end{definition}

%









We can now state our main result that was conjectured in previous work for $d\geq 5$~(\cite{TWNijnmf26}). Given an edge $e := (\bm p_j, \bm p_k)$ of the input triangulation, it is an equality between the sum around $e$ of directed-hyperarea vectors of $(d-1)$-faces, and the sum of directed-hyperarea vectors of the $(d-1)$-dimensional faces of the median-dual region containing $\frac{\bm p_1+\bm p_2}2$ (see Figure~\ref{fig:equality}).

\begin{theorem}
    \label{thm:equality}
    Suppose that we construct a median-dual region around an interior node $\bm{p}_{j} \in \mathbb{R}^{d}$. In addition, let $\bm p_k$ be a node such that $(\bm p_j, \bm p_k)$ is an edge of the input triangulation that is not on the boundary. Under these circumstances, the following identity holds:
    \begin{align}
         \sum_{\substack{F\text{ is a complete flag}\\\text{starting with }\bm p_j, \bm p_k}} \bm n_{\bm p_j}^{C_F} = \frac{2}{d(d+1)} \sum_{\substack{T\text{ is a $d$-face}\\\text{containing }\bm p_j,\bm p_k}} \bm{n}_{\bm p_j}^{T}.
    \label{vector_identity_conjecture}
    \end{align}
    \label{directed_hyperarea_conjecture}
\end{theorem}

\subsection{Identities from linear algebra}

As mentioned in Remark~\ref{rem:vector}, the components of a directed-hyperarea vector are obtained by computing the signed volumes of the projection of simplexes on $\mathbb R^{d-1}$. We first prove Remark~\ref{rem:vector}, then we prove some equalities between signed volumes of a simplex and another simplex obtained with barycentric coordinates (Lemma~\ref{lem:signedvolume}). This leads to an equality between the directed-hyperarea vector associated to a facet of a median-dual region, and the directed-hyperarea vector associated to a $(d-1)$-dimensional simplex where $d-1$ of its $d$ points are input nodes of $\mathcal P$ (Lemma~\ref{lem:pseudovector} and Corollary~\ref{cor:pseudovector}).

\begin{proof}[Proof of Remark~\ref{rem:vector}]
    First, we prove that the norm of $\bm n^T_{\bm p_1}$ is the volume of $H_{\bm p_1}$.

    For $2\leq k \leq d$, let $\bm v_k = \bm p_k - \bm p_{d+1}$ and let us denote the matrix $B$:
    \[ B := \bordermatrix{
&\bm v_2 & \cdots & \bm v_d\cr
x_1 & \vdots &  & \vdots \cr
\,\vdots& \vdots &  & \vdots \cr
x_{d}&\vdots &  & \vdots} \]

    Let $N_k$ be the square sub-matrix obtained by removing the $k$-th row of $B$. By subtracting the last column of $M_{k,1}$ from each of the other columns, and by expanding the determinant along the last row, we see that:
    \[\det(N_k) = \det(M_{k,1}).\]
    Thus, using the Cauchy-Binet formula, we have:
    \begin{align*}
      \det(B^T B) &= \sum_{k=1}^d \det(N_k)^2\\
                  &= \sum_{k=1}^d \det(M_{k,1})^2.
    \end{align*}
    Moreover, notice that the quantity $B^T B$ is the Gram matrix associated to the vectors $\bm v_2,\ldots,\bm v_d$, and thus, $\frac{\det(B^T B)}{(d-1)!^2}$ is the square of the volume of the simplex spanned by $\bm v_2, \ldots, \bm v_d$, that is $H_{\bm p_1}$.

    Next, let $\bm v$ be any vector parallel to $H_{\bm p_1}$ (i.e., in $\operatorname{span}(\bm v_2,\ldots,\bm v_d)$). Prepending $\bm v$ to $B$ yields a matrix of determinant $0$. Expanding along the first column gives $\sum_{k=1}^d (-1)^{k+1} v_k \det(N_k) = (-1)^{1-\eta(A)}(d-1)!\, (\bm v \cdot \bm n^T_{\bm p_1}) = 0$, so $\bm n^T_{\bm p_1}$ is orthogonal to $H_{\bm p_1}$. Finally, subtracting column $2$ of $A$ from column $1$ leaves $\det(A)$ unchanged and places $(\bm p_1 - \bm p_2, 0)^T$ in column $1$; expanding along column $1$ yields $(\bm p_2 - \bm p_1)\cdot \bm n^T_{\bm p_1} = \frac{|\det(A)|}{(d-1)!} > 0$, confirming that $\bm n^T_{\bm p_1}$ points opposite to~$\bm p_1$.
\end{proof}


\begin{lemma}
\label{lem:signedvolume}
Let $\bm q_1,\ldots,\bm q_d$ be $d$ points of $\mathbb R^{d-1}$, and let $\bm r_1,\ldots,\bm r_d$ be the points defined by $\bm r_k = \frac{2 \bm q_1 + \bm q_2 + \cdots + \bm q_k} {k+1}$. Then:
\[ \svol(\bm r_1,\ldots,\bm r_d) = \frac 2 {(d+1)!} \svol(\bm q_1,\ldots,\bm q_d). \]
\end{lemma}
\begin{proof}

Let $Q$ and $R$ be the matrices associated to the vectors $\bm q_1,\ldots,\bm q_d$, and to the vectors $\bm r_1,\ldots,\bm r_d$ respectively:

\[ Q := \bordermatrix{
&\bm q_1 & \cdots & \bm q_d\cr
x_1 & \hspace{2em}\vdots\hspace{2em} & \hspace{2em}\hspace{2em} & \hspace{3em}\vdots\hspace{3em} \cr
\,\vdots& \vdots & & \vdots \cr
x_{d-1}&\vdots &  & \vdots \cr
&1 & \cdots & 1 \cr}, \]

\[ R := \bordermatrix{
&\bm r_1 & \cdots & \bm r_d\cr
x_1 & \hspace{2em}\vdots\hspace{2em} & \hspace{2em}\hspace{2em} & \hspace{3em}\vdots\hspace{3em} \cr
\,\vdots& \vdots & & \vdots \cr
x_{d-1}&\vdots &  & \vdots \cr
&1 & \cdots & 1 \cr}. \]

In addition, let $W=(w_{ij})_{1\leq i,j\leq d}$ be the matrix of weights:
\[
W :=
  \begin{pmatrix}
    1 & \frac 2 3 & \frac 2 4 & \cdots \\
      & \frac 1 3 & \frac 1 4 & \cdots \\
      &           & \frac 1 4 & \cdots \\
      &           &           & \ddots 
  \end{pmatrix}, \qquad \text{ with } w_{i,j} = \begin{cases} \frac 2 {j+1} & \text{if } i=1\\ \frac 1 {j+1} & \text{if } 1 < i \leq j\\ 0 & \text{otherwise}\end{cases}.\]

Then, we notice that $R = Q W$, so $\det(R) = \det(Q)\det(W)$, and dividing by $(d-1)!$ yields $\svol(\bm r_1,\ldots,\bm r_d) = \svol(\bm q_1,\ldots,\bm q_d)\det(W)$.
Finally, $\det(W) = \frac 1 {\prod_{k=2}^d (k+1)} = \frac 2 {(d+1)!}$, which allows us to conclude.
\end{proof}

\begin{figure}
    \centering
    \includegraphics[height=17em]{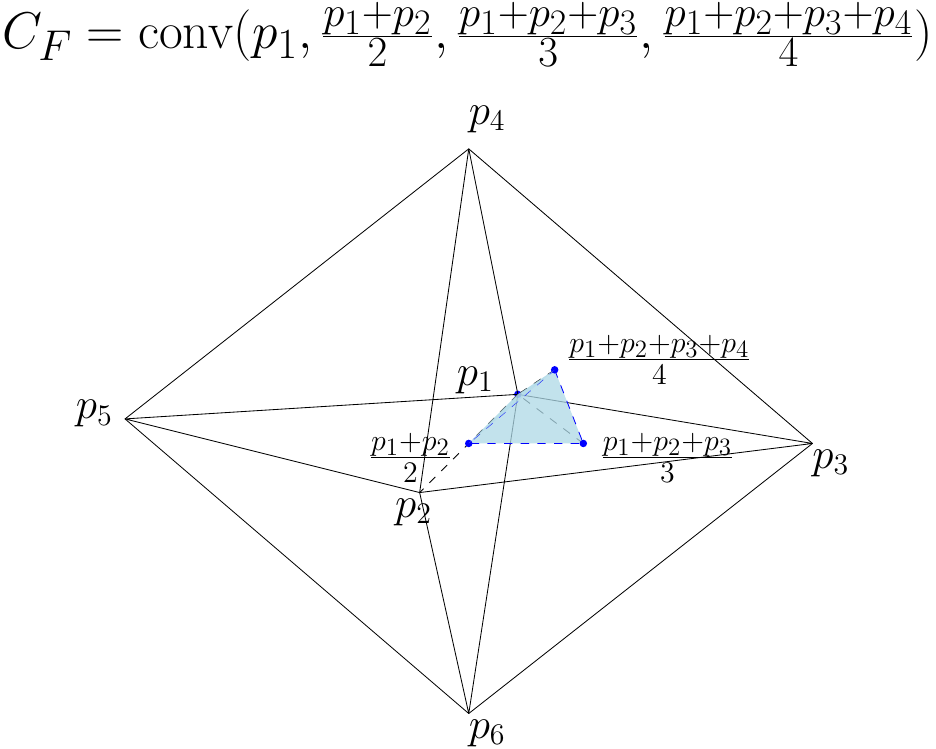}
    \includegraphics[height=17em]{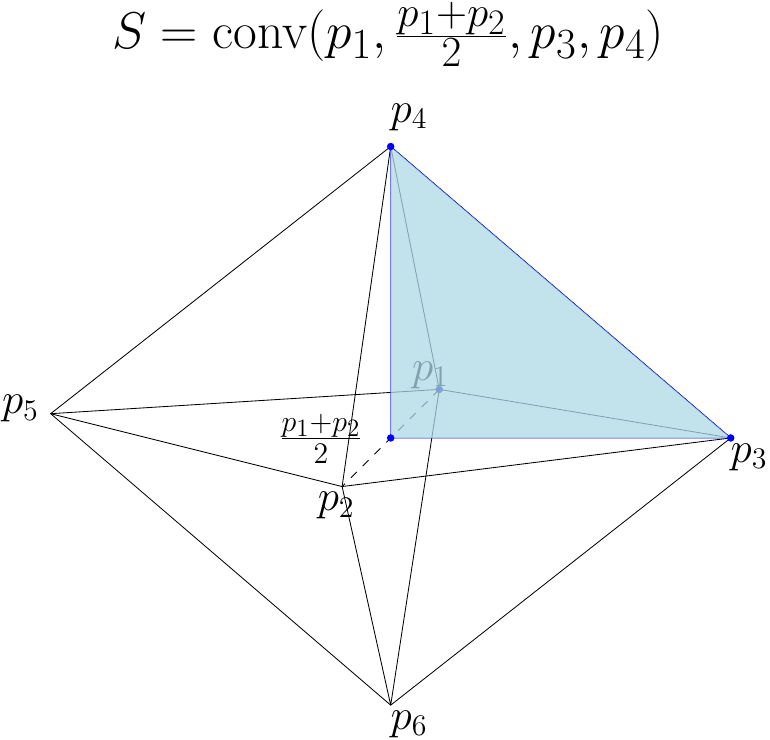}
    \caption{A simplex associated to the complete flag $(\bm p_1,\bm p_2,\bm p_3, \bm p_4)$ on the left, and to a $d$-face as defined in Lemma~\ref{lem:pseudovector} and Corollary~\ref{cor:pseudovector}.}
    \label{fig:CS}
\end{figure}

\begin{lemma}
\label{lem:pseudovector}
Let $\bm p_1$ be a node of $\mathcal P$, $F := (\bm p_1,\ldots,\bm p_{d+1})$ be a complete flag, and $S$ be the $d$-dimensional simplex defined as the convex hull of $\bm p_1, \frac{\bm p_1 + \bm p_2} 2$ and the nodes $\bm p_3,\ldots,\bm p_{d+1}$ of $\mathcal P$. Then:
\[ \bm n^{C_F}_{\bm p_1} = \frac 2 {(d+1)!} \bm n^S_{\bm p_1}.\]
See Figure~\ref{fig:CS}.
\end{lemma}

\begin{proof}
According to Remark~\ref{rem:vector}, up to a sign, the first component of $\bm n^S_{\bm p_1}$ is $\frac{1}{(d-1)!}$ times the determinant of the $d\times d$ matrix:

\[ A := \bordermatrix{
&\frac {\bm p_1+\bm p_2} 2 & \bm p_{3} & \cdots & \bm p_{d+1}\cr
x_2 & \vdots &  \vdots & & \vdots \cr
\,\vdots& \vdots &\vdots& & \vdots \cr
x_{d}&\vdots &\vdots &  & \vdots \cr
&1 & 1 & \cdots & 1 \cr}, \]
and the first component of $\bm n^{C_F}_{\bm p_1}$ is $\frac{1}{(d-1)!}$ times the determinant of the $d\times d$ matrix:
\[ B := \bordermatrix{
&\frac {\bm p_1+\bm p_2} 2 & \cdots & \frac{\bm p_1+\cdots+\bm p_{d+1}}{d+1}\cr
x_2 & \hspace{2em}\vdots\hspace{2em} & \hspace{2em}\hspace{2em} & \hspace{3em}\vdots\hspace{3em} \cr
\,\vdots& \vdots & & \vdots \cr
x_{d}&\vdots &  & \vdots \cr
&1 & \cdots & 1 \cr}. \]

Let $\bm q_1 \in \mathbb R^{d-1}$ be the last $d-1$ coordinates of $\frac{\bm p_1 + \bm p_2}{2}$, and for $2 \leq k \leq d$, let $\bm q_k \in \mathbb R^{d-1}$ be the last $d-1$ coordinates of $\bm p_{k+1}$. Setting $\bm r_k = \frac{2\bm q_1 + \bm q_2 + \cdots + \bm q_k}{k+1}$ yields the last $d-1$ coordinates of $\frac{\bm p_1 + \cdots + \bm p_{k+1}}{k+1}$. By Lemma~\ref{lem:signedvolume},
\[
  \frac{\det(B)}{(d-1)!} = \svol(\bm r_1,\ldots,\bm r_d) = \frac{2}{(d+1)!}\svol(\bm q_1,\ldots,\bm q_d) = \frac{2}{(d+1)!}\frac{\det(A)}{(d-1)!}.
\]
The same argument applies to every coordinate $i \in \{1,\ldots,d\}$. Since the sign factor $(-1)^{\eta(\cdot)}$ in Remark~\ref{rem:vector} is independent of the coordinate index $i$, the vectors $\bm n^{C_F}_{\bm p_1}$ and $\bm n^S_{\bm p_1}$ are collinear with $\bm n^{C_F}_{\bm p_1} = \pm \frac{2}{(d+1)!}\bm n^S_{\bm p_1}$. Because both point away from $\bm p_1$ across the common facet hyperplane containing $\frac{\bm p_1+\bm p_2}{2}$, both have positive inner product with $\frac{\bm p_1+\bm p_2}{2} - \bm p_1 = \frac{1}{2}(\bm p_2 - \bm p_1)$, which fixes the sign to $+$ and gives $\bm n^{C_F}_{\bm p_1} = \frac{2}{(d+1)!}\bm n^S_{\bm p_1}$.


\end{proof}

This result is valid for a complete flag, and can be extended to all the complete flags of a given $d$-face that contains $\bm p_1$.

\begin{corollary}{}
\label{cor:pseudovector}
Let $\bm p_1$ and $\bm p_2$ be two nodes that form an edge of the input triangulation. Let $T$ be a $d$-face containing $\bm p_1$ and $\bm p_2$ and the nodes $\bm p_3, \ldots, \bm p_{d+1}$, and let $S$ be the $d$-dimensional simplex defined as the convex hull of $\bm p_1, \frac{\bm p_1+\bm p_2}2,\bm p_3,\ldots,\bm p_{d+1}$. Then:
\[
\sum_{\substack{F\text{ a complete flag}\\\text{starting with }\bm p_1, \bm p_2\\\text{ contained in }T}} \bm n_{\bm p_1}^{C_F} = \frac 2 {d(d+1)} \bm n^S_{\bm p_1}.
\]

\end{corollary}
\begin{proof}
    First, the number of complete flags starting with $\bm p_1, \bm p_2$ and contained in $T$ corresponds to the number of permutations of the nodes $\bm p_3, \ldots, \bm p_{d+1}$, that is $(d-1)!$. Then, for each complete flag $F$ contained in $T$, Lemma~\ref{lem:pseudovector} ensures that $\bm n^{C_F}_{\bm p_1} = \frac 2 {(d+1)!} \bm n^S_{\bm p_1}$. Thus, the sum on the left hand side of the equality is $(d-1)!$ times $\frac 2 {(d+1)!} \bm n^S_{\bm p_1}$, hence the result.

\end{proof}

\subsection{Identities from discrete exterior calculus}
Corollary~\ref{cor:pseudovector} shows an equality between the directed-hyperarea vectors associated to the median-dual region and the directed-hyperarea vector associated to a specific $d$-dimensional simplex where a node of the input triangulation has been replaced by the middle point of an edge. However, we have not yet proved an equality with the directed-hyperarea vector associated to the faces of the input triangulation. This is the goal of this section.

In  the following, let $\bm p_1$ and $\bm p_2$ be two nodes that form an edge of the input triangulation. Furthermore, assume that the edge is not on the boundary of the input domain. Let $T_1,\ldots,T_M$ be all the $d$-faces that contain $\bm p_1$ and $\bm p_2$. For a given $k$ between $1$ and $M$, denote by $\bm p_1, \bm p_2, \bm p_{k,3}, \ldots, \bm p_{k,d+1}$ the vertices of $T_k$. Denote also by:
\begin{itemize}
    \item $S_k$ the $d$-dimensional simplex defined as the convex hull of $\bm p_1, \frac{\bm p_1 + \bm p_2}{2}, \bm p_{k,3}, \ldots, \bm p_{k,d+1}$,
    \item $V_k$ the $d$-dimensional simplex defined as the convex hull of $\frac{\bm p_1 + \bm p_2}{2}, \bm p_2, \bm p_{k,3}, \ldots, \bm p_{k,d+1}$,
    \item $L_k$ the $(d-1)$-dimensional face defined as the convex hull of $\frac{\bm p_1 + \bm p_2} 2, \bm p_{k,3}, \ldots, \bm p_{k,d+1}$,
    \item $U_k$ the $(d-1)$-dimensional face defined as the convex hull of $\bm p_2, \bm p_{k,3}, \ldots, \bm p_{k,d+1}$.
\end{itemize}
\begin{figure}[ht]
    \centering
    \includegraphics[height=15em]{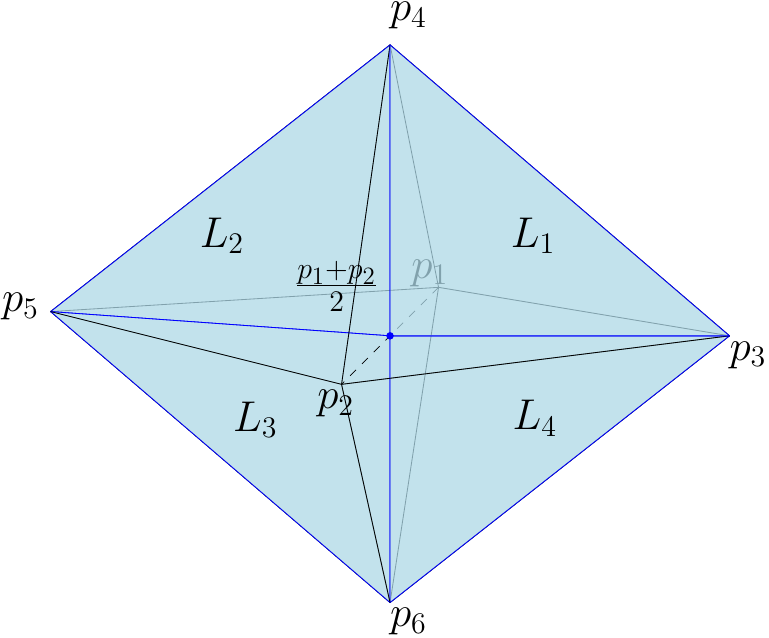}
    \includegraphics[height=15em]{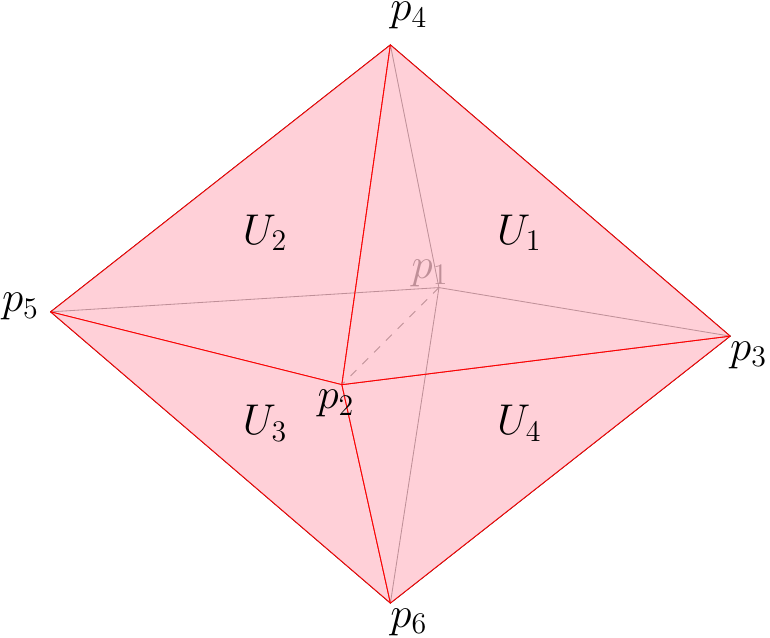}
    \caption{The $(d-1)$-dimensional simplices $L_k$ (left) and $U_k$ (right) associated with the $d$-faces containing $(\bm p_1, \bm p_2)$.}
    \label{fig:LU}
\end{figure}
We note that $L_k$ and $U_k$ are illustrated in Figure~\ref{fig:LU}.
  
\begin{lemma}
\label{lem:boundary}
Let $V$ be the union of the $V_k$ for $k$ from $1$ to $M$. The $(d-1)$-dimensional faces on the boundary of $V$ are the $L_k$ and the $U_k$.
\end{lemma}
\begin{proof}
    Since $V$ is the union of the simplexes $V_k$, the faces on the boundary of $V$ are also faces on the boundary of a $V_{k_0}$ for a specific $1 \leq k_0 \leq M$.
    
    Let $B$ be a $(d-1)$-dimensional face on the boundary of $V$, associated to a face of $V_{k_0}$. Assume, for the sake of contradiction, that $B$ contains $\frac{\bm p_1+\bm p_2}2$ and $\bm p_2$. This implies that the corresponding $(d-1)$-face of $T_{k_0}$ containing $\bm p_1$ and $\bm p_2$ is on the boundary of the domain, and in particular that the edge $(\bm p_1, \bm p_2)$ is on the boundary of the domain, which is a contradiction.  Thus, $B$ cannot contain $\frac{\bm p_1+\bm p_2}2$ and $\bm p_2$ simultaneously. In particular, it is one of the faces $L_k$ or $U_k$.
    
    Reciprocally, consider $L_{k_0}$ (resp. $U_{k_0}$). If $L_{k_0}$ is not on the boundary of $V$, then it is on the boundary of two $d$-dimensional simplexes of the triangulation of $V$ by the $V_k$. However, by construction, $V_{k_0}$ is the only $d$-dimensional simplex that has $L_{k_0}$ (resp. $U_{k_0})$ on its boundary. Thus $L_{k_0}$ and $U_{k_0}$ are both on the boundary of $V$.
    
\end{proof}



We can now prove Theorem~\ref{thm:equality} using the discrete version of Stokes' theorem (see for example~\cite[Remark 5.1]{DHLMarxiv05}).

\begin{proof}[Proof of Theorem~\ref{thm:equality}]

  Without loss of generality, we relabel $\bm p_j, \bm p_k$ as $\bm p_1, \bm p_2$. For a given $(d-1)$-dimensional face $L_{k}$, the directed-hyperarea vector pointing outside $V$ is $\bm n^{V_k}_{\bm p_2}$. Similarly, the directed-hyperarea vector associated to $U_k$ pointing outside $V$ is $\bm n^{V_k}_{\frac{\bm p_1+\bm p_2}2}$. Using the discrete version of the generalized Stokes' theorem~\cite[Remark 5.1]{DHLMarxiv05}, we deduce that:
  \[\sum_{k=1}^M \bm n^{V_k}_{\bm p_2} + \sum_{k=1}^M \bm n^{V_k}_{\frac{\bm p_1+\bm p_2}2}= 0. \]

  Moreover, by construction, for any $1\leq k\leq M$ we have $\bm n^{V_k}_{\bm p_2} = -\bm n^{S_k}_{\bm p_1}$ and $\bm n^{V_k}_{\frac{\bm p_1+\bm p_2}2} = \bm n^{T_k}_{\bm p_1}$. Thus, this leads to:
  \[ \sum_{k=1}^M \bm n^{S_k}_{\bm p_1} = \sum_{k=1}^M \bm n^{T_k}_{\bm p_1}.\]
  Combining this equality with the equality of Corollary~\ref{cor:pseudovector}, leads to:

  \[ \sum_{\substack{F\text{ is a complete flag}\\\text{starting with }\bm p_1, \bm p_2}} \bm n_{\bm p_1}^{C_F} = \frac 2 {d(d+1)} \sum_{k=1}^M \bm n^{S_k}_{\bm p_1} = \frac 2 {d(d+1)} \sum_{k=1}^M \bm n^{T_k}_{\bm p_1},\]
  which concludes the proof.

\end{proof}

\section{Boundary considerations}
\label{sec:boundary}

In the case where some $(d-1)$-faces containing $(\bm p_1, \bm p_2)$ lie on the boundary of the input domain, Theorem~\ref{thm:equality} can be adapted by taking into account the directed-hyperarea vectors on the $(d-1)$-faces of the boundary. If $T$ is a $(d-1)$-face on the boundary of the input domain, we denote by $\bm n^T$ the unique vector orthogonal to $T$, with norm $\vol(T)$, pointing outward to the input triangulation. We can now state the equality for the general case where $\bm p_1$ and $\bm p_2$ are not necessarily in the interior of the input domain.

\begin{theorem}
    \label{thm:general}
    Suppose that we construct a median-dual region around any node $\bm{p}_{j} \in \mathcal{P}$ (either interior or on the boundary). 
    In addition, let $\bm p_k$ be a node such that $(\bm p_j, \bm p_k)$ is an edge of the input triangulation. Under these circumstances, the following identity holds:
    \begin{align}
         \sum_{\substack{F\text{ is a complete flag}\\\text{starting with }\bm p_j, \bm p_k}} \bm n_{\bm p_j}^{C_F} = \frac{2}{d(d+1)} \sum_{\substack{T\text{ is a $d$-face}\\\text{containing }\bm p_j,\bm p_k}} \bm{n}_{\bm p_j}^{T} + \frac 1{d(d+1)}\sum_{\substack{B\text{ is a $(d-1)$-face}\\\text{containing }\bm p_j,\bm p_k\\\text{on the boundary}}} \bm n^B.
    \end{align}

\end{theorem}
\begin{proof}
    Without loss of generality, we relabel $\bm p_j, \bm p_k$ as $\bm p_1, \bm p_2$.
    
    First, the equality in Corollary~\ref{cor:pseudovector} holds in the case of $d$-faces on the boundary of the input triangulation. Thus, with the notation of the previous section, it remains to compute $\sum_{k=1}^M \bm n^{S_k}_{\bm p_1}$. As in Lemma~\ref{lem:boundary}, this can be done with a discrete version of the generalized Stokes' theorem.

    Let $B_1, \ldots, B_j, \ldots, B_N$ be the $(d-1)$-faces  on the boundary of the input triangulation and containing $\bm p_1$ and $\bm p_2$, and denote by $\bm p_1, \bm p_2, \bm p_{j,3}, \ldots, \bm p_{j,d}$ the vertices of $B_j$.  Moreover, for $1\leq j \leq N$, let $C_j$ be the $(d-1)$-dimensional simplex defined as the convex hull of $\frac{\bm p_1+\bm p_2}2, \bm p_2, \bm p_{j,3},\ldots,\bm p_{j,d}$.
    
    In this case, the $(d-1)$-dimensional simplices on the boundary of $V$ are the $L_k$, the $U_k$, and the $C_j$.
    
    Indeed, $L_k$ and $U_k$ are on the boundary of one $d$-dimensional simplex of the triangulation of $V$, so they are on the boundary of $V$. By construction, $C_j$ is on the boundary of the input triangulation, so it is also on the boundary of $V$. Reciprocally, as in the proof of Lemma~\ref{lem:boundary}, if a $(d-1)$-dimensional simplex containing $\frac{\bm p_1 + \bm p_2}2$ and $\bm p_2$ is on the boundary of $V$, it is adjacent to only one $d$-dimensional simplex $V_k$ and thus it is on the boundary of the input domain.

    Thus, applying the discrete version of the generalized Stokes' theorem, we get:
    \[ \sum_{k=1}^M \bm n^{S_k}_{\bm p_1} = \sum_{k=1}^M \bm n^{T_k}_{\bm p_1} + \sum_{j=1}^N \bm n^{C_j}.\]

    Finally, since $C_j \subset B_j$ lies in the same boundary hyperplane with the same outward unit normal, and is obtained from $B_j$ by replacing the edge $(\bm p_1,\bm p_2)$ with $(\frac{\bm p_1 + \bm p_2}{2}, \bm p_2)$, we have $\vol(C_j) = \frac{1}{2}\vol(B_j)$ and hence $\bm n^{C_j} = \frac{1}{2}\bm n^{B_j}$. Substituting this and applying Corollary~\ref{cor:pseudovector} yields
    \[
      \sum_{\substack{F\text{ is a complete flag}\\\text{starting with }\bm p_1, \bm p_2}} \bm n_{\bm p_1}^{C_F}
      = \frac{2}{d(d+1)}\sum_{k=1}^M \bm n^{S_k}_{\bm p_1}
      = \frac{2}{d(d+1)}\sum_{k=1}^M \bm n^{T_k}_{\bm p_1} + \frac{1}{d(d+1)}\sum_{j=1}^N \bm n^{B_j},
    \]
    which concludes the proof.
    
\end{proof}


\bibliographystyle{plainurl}
\bibliography{references}

\section*{AI statement}
We used Google Gemini to check the proofs and provide some suggestions for edits. 

\end{document}